\documentclass[11pt,a4paper,reqno]{amsart}

\usepackage{amssymb}
\usepackage[a4paper,hmargin=1.15in,vmargin=0.98in,includeheadfoot,
  headheight=14pt,headsep=14pt,footskip=22pt]{geometry}
\usepackage[unicode,hidelinks]{hyperref}

\numberwithin{equation}{section}
\newtheorem{theorem}{Theorem}[section]
\newtheorem{lemma}[theorem]{Lemma}
\newtheorem{corollary}[theorem]{Corollary}
\theoremstyle{remark}
\newtheorem*{remark}{Remark}
\theoremstyle{definition}
\newtheorem*{alonquestion}{Question (Alon)}

\newcommand{\T}{\mathbb T}
\newcommand{\Z}{\mathbb Z}
\newcommand{\F}{\mathbb F}
\newcommand{\one}{\mathbf 1}
\newcommand{\paperdoi}[1]{DOI~\href{https://doi.org/#1}{\nolinkurl{#1}}}

\makeatletter
\@ifundefined{subjclassname@2020}{%
  \@namedef{subjclassname@2020}{\textup{2020} Mathematics Subject Classification}}{}
\makeatother

\title[Equilateral subgroups of the torus]{Sharp asymptotics for equilateral
subgroups of the \(\ell_1\) and \(\ell_2\) tori}
\author{Aimin Guo}
\address{School of Mathematics and Statistics, Anhui Normal University,
Wuhu 241002, Anhui, P. R. China}
\email{18339681864@163.com}

\begin{document}

\begin{abstract}
For \(p=1,2\), we prove that the largest finite equilateral subgroup
of the \(n\)-dimensional torus with the product \(\ell_p\) metric
has order \((\pi^2/4+o(1))n\) as \(n\to\infty\).

In Question~7 of the 2026 Oberwolfach report on combinatorics, Alon
asked whether the maximum size of an equilateral set in the product
\(\ell_p\) metric on the \(n\)-dimensional torus is \(2n+1\) whenever
\(2n+1\) is prime. We answer this question negatively for both \(p=1\)
and \(p=2\). In dimension \(36\), the maximum subgroup order is \(81\)
in both metrics, exceeding the prime \(73=2\cdot36+1\).
For \(p=1\), a subgroup of order \(18\) in dimension \(8\) also
exceeds the prime \(17=2\cdot8+1\).

For \(p\ge3\) and every odd composite \(m\), we show that
\((\Z/m\Z)^2\) cannot be embedded as an equilateral subgroup of
a torus with the product \(\ell_p\) metric.
\end{abstract}

\maketitle

\section{Introduction}

Write \(\T=\mathbb R/\Z\) for the circle and \(\T^n\) for its
\(n\)-fold product, where \(n\ge1\) is an integer. For \(t\in\T\)
and any real representative \(\widetilde t\) of \(t\), put
\[
 \rho(t)=\min_{k\in\Z}|\widetilde t-k|.
\]
In expressions involving \(\rho\), real arguments are read modulo \(1\).
For a real exponent \(1\le p<\infty\) and points
\(x=(x_1,\ldots,x_n)\), \(y=(y_1,\ldots,y_n)\) in \(\T^n\), define
the product \(\ell_p\) metric by
\[
 d_p(x,y)=\left(\sum_{j=1}^n\rho(x_j-y_j)^p\right)^{1/p}.
\]
A subset of a metric space is called \emph{equilateral} if the distances
between distinct points are all equal. Write \(e_p(n)\) for the largest
size of an equilateral subset of \((\T^n,d_p)\), and \(s_p(n)\) for the
largest order of a finite equilateral subgroup of \((\T^n,d_p)\). Thus
\(s_p(n)\le e_p(n)\).

Since \(d_p\) is translation invariant, a finite subgroup is
equilateral if and only if all its nonzero points are at the
same distance from the origin.

Petty \cite{Petty} established general bounds for equilateral sets
in finite-dimensional normed spaces. The problem of
determining their maximum size in \((\mathbb R^n,\ell_p)\) is usually
associated with Kusner. See Swanepoel \cite[Section~1.2]{Swanepoel}
for the history of the question and Alon and Pudl\'ak
\cite{AlonPudlak} for general bounds in \(\ell_p\).

In the torus setting, Bilyk, Nagel and Ruohoniemi \cite{BNR} studied
point configurations with a common multiset of coordinate distances
in connection with tensor-product energy minimization. Motivated by
that work, Kravitz and Steinerberger suggested the product-metric
equilateral-set problem studied by Alon \cite[Introduction]{Alon}.
For the metric \(d_p\) above, Alon \cite[Theorem~1.2]{Alon} obtained
\[
 2n\le e_p(n)\le C_p n^{2+2/\lfloor p\rfloor}
 \qquad(1\le p<\infty)
\]
with \(C_p\) depending only on \(p\), and showed that \(e_p(n)\ge2n+1\)
when \(2n+1\) is prime. In the same preprint, Alon conjectured a
linear upper bound for each fixed \(p\). At the 2026 Oberwolfach
workshop on combinatorics, he asked the following two-part question
\cite[p.~71, Question~7]{OWR}.

\begin{alonquestion}
For each fixed \(1\le p<\infty\), does there exist a constant \(C_p\)
such that \(e_p(n)\le C_p n\) for every \(n\)? If \(2n+1\) is prime,
is \(e_p(n)=2n+1\)?
\end{alonquestion}

Ge, Xu and Zhou \cite[Theorems~1.5--1.7]{GXZ} proved the bounds
\[
 e_p(n)=
 \begin{cases}
  O_p(n\log(2n)), & 1\le p\le2,\\
  O_p(n^{3/2-1/p}), & p>2,
 \end{cases}
\]
where the implicit constants may depend on \(p\). They extended the
\(2n+1\)-point construction to odd prime powers \(2n+1\) and obtained
\(4n+1\)-point configurations for certain exponents \(p>2\), giving
counterexamples to the proposed exact value for those exponents.

Alon's prime construction is a cyclic subgroup. Allowing all
finite equilateral subgroups leads to the extremal problem for
\(s_p(n)\).

\begin{theorem}\label{thm:main}
Let \(p\in\{1,2\}\). For every positive integer \(n\),
\begin{equation}\label{eq:upper-main}
 s_p(n)\le \max\left\{2n+1,\frac{\pi^2}{4}n\right\}.
\end{equation}
Moreover,
\begin{equation}\label{eq:limit-main}
 \lim_{n\to\infty}\frac{s_p(n)}{n}=\frac{\pi^2}{4}.
\end{equation}
\end{theorem}

\begin{theorem}\label{thm:higher}
For \(p\ge3\) and every odd composite \(m\), the group \((\Z/m\Z)^2\)
has no \(d_p\)-equilateral embedding as a subgroup of any torus.
\end{theorem}

\begin{corollary}\label{cor:alon}
In dimensions \(36\) and \(8\), we have
\[
 \begin{aligned}
  s_p(36)&=81, & e_p(36)&\ge81>73=2\cdot36+1 \quad(p=1,2),\\
  s_1(8)&=18, & e_1(8)&\ge18>17=2\cdot8+1.
 \end{aligned}
\]
Both \(73\) and \(17\) are prime. For \(p=1,2\), one also has
\(e_p(n)>2n+1\) for all sufficiently large \(n\).
\end{corollary}

The question of a linear upper bound for arbitrary equilateral sets
in the product \(\ell_1\) and \(\ell_2\) metrics is also posed in
\cite[Question~6.2]{GXZ}.

A finite subgroup of exponent \(m\) can be viewed as a linear code
over \(\Z/m\Z\) via the coordinatewise embedding
\(z+m\Z\mapsto z/m+\Z\). Equidistance for \(d_1\) or \(d_2\)
corresponds to constant Lee or squared Lee weight, respectively,
on nonzero codewords.

For the Lee metric, Plotkin bounds, and Lee-equidistant codes over
residue rings, see \cite{Lee,ChiangWolf,Satyanarayana,BW,GBK}.
Bounds for the squared Lee weight at fixed alphabet size appear in
\cite[Theorem~6.1]{Luojun}.

Wood's coordinate multiplicity formulas for the Lee and squared
Lee weights apply to arbitrary moduli
\cite[Theorems~9.1 and~10.2--10.4]{Wood}. Dyshko
\cite[Theorems~1 and~2]{Dyshko} proved the corresponding extension
theorems. Lemma~\ref{lem:multiplicities} gives a self-contained Fourier
proof of Wood's formulas in the torus setting. Theorem~\ref{thm:main}
determines the sharp asymptotic constant when the group structure
and exponent may vary with the dimension.

For odd \(m\ge3\), \eqref{eq:count-primitive} gives the shortest
length of a free rank-two code of constant Lee or squared Lee weight.

\section{Auxiliary lemmas}

Theorem~\ref{thm:main} uses an explicit construction and Wood's
character-multiplicity formula. Theorem~\ref{thm:higher} uses
comparisons of circle moments.

We use the primitive-character code prescribed by Wood's multiplicity
formulas for a free rank-two module over an odd residue ring
\cite[Theorems~9.1 and~10.2]{Wood}.
For the construction, let \(m\ge3\) be odd. A vector \((a,b)\) modulo
\(m\) is called \emph{primitive} if \(\gcd(a,b,m)=1\). Let \(V_m\)
consist of one representative from each pair of opposite primitive
vectors. Each such pair has two elements because multiplication by
two is invertible modulo \(m\) and a primitive vector is nonzero.

Let \(n_m=|V_m|\). Throughout, the index \(q\) in a product ranges
over primes. For integers \(e\ge1\), write \(q^e\parallel m\)
when \(q^e\mid m\) but \(q^{e+1}\nmid m\).

For each \(q^e\parallel m\), there are \(q^{2e-2}\) vectors
modulo \(q^e\) with both coordinates divisible by \(q\).
The Chinese remainder theorem gives
\begin{equation}\label{eq:count-primitive}
 n_m=\frac12\prod_{q^e\parallel m}(q^{2e}-q^{2e-2})
    =\frac{m^2}{2}\prod_{q\mid m}(1-q^{-2}).
\end{equation}
Use \(V_m\) as the coordinate index set for the torus
\(\T^{V_m}\), identified with \(\T^{n_m}\), and define
\[
 \begin{aligned}
  \Phi_m\colon(\Z/m\Z)^2 &\longrightarrow \T^{V_m},\\
  (u,v)&\longmapsto
    \left(\frac{au+bv}{m}+\Z\right)_{(a,b)\in V_m}.
 \end{aligned}
\]
The two pairs \(\{\pm(1,0)\}\) and \(\{\pm(0,1)\}\) occur among the
primitive vectors. If \(\Phi_m(u,v)=0\), these two coordinates force
\(u=v=0\) in \(\Z/m\Z\). Thus \(\Phi_m\) is an injective homomorphism.

For an integer \(r\ge1\) and a real \(t>0\), write
\[
 \mathcal M_t(r)=\frac1r\sum_{j=0}^{r-1}\rho(j/r)^t
\]
for the \(t\)-th moment of the distance to \(0\) on the subgroup
of \(\T\) of order \(r\). In particular, \(\mathcal M_t(1)=0\).

\begin{lemma}\label{lem:construction}
Let \(m\ge3\) be odd. For every nonzero \(x\in(\Z/m\Z)^2\),
\[
 d_1(\Phi_m(x),0)=\frac{n_m}{4},
 \qquad
 d_2(\Phi_m(x),0)^2=\frac{n_m}{12}.
\]
\end{lemma}

\begin{proof}
Fix \(p\in\{1,2\}\) and put \(c_1=1/4\) and \(c_2=1/12\).
In the circle subgroup of odd order \(r=2h+1\), each positive
distance \(j/r\) from the origin occurs twice, for \(1\le j\le h\).
Consequently,
\begin{align*}
 \mathcal M_1(r)
 &=\frac2{r^2}\sum_{j=1}^h j
 =\frac{h(h+1)}{r^2}
 =\frac14(1-r^{-2}),\\
 \mathcal M_2(r)
 &=\frac2{r^3}\sum_{j=1}^h j^2
 =\frac{h(h+1)(2h+1)}{3r^3}
 =\frac1{12}(1-r^{-2}).
\end{align*}

Write \(x=(u,v)\), using integer representatives. Set
\[
 g_d=\gcd(u,v,d)\qquad(d\mid m).
\]
The map
\((a,b)\mapsto au+bv\) modulo \(d\) has image \(g_d(\Z/d\Z)\)
of order \(d/g_d\). Its fibers all have the same size, so the two
moment formulas give
\begin{equation}\label{eq:fullsum}
 \sum_{a,b\bmod d}\rho\left(\frac{au+bv}{d}\right)^p
 = d^2\mathcal M_p(d/g_d)
 = c_p(d^2-g_d^2).
\end{equation}

Let \(\mu\) be the M\"obius function and write \(\one_{\mathcal E}\)
for the indicator of a condition \(\mathcal E\). Then
\[
 \one_{\gcd(a,b,m)=1}
 =\sum_{\substack{k\mid m\\k\mid a,\ k\mid b}}\mu(k).
\]
In the summand for \(k\), write \(a=ka'\), \(b=kb'\) and \(d=m/k\).
The primed variables then range over all residues modulo \(d\).
Also, \((a,b)\) and \((-a,-b)\) give equal distances. Thus
\begin{align}
 d_p(\Phi_m(x),0)^p
 &=\frac12\sum_{k\mid m}\mu(k)
       \sum_{a',b'\bmod m/k}\rho\left(\frac{a'u+b'v}{m/k}\right)^p
       \notag\\
 &=\frac{c_p}{2}\sum_{d\mid m}\mu(m/d)(d^2-g_d^2),
 \label{eq:mobius-construction}
\end{align}
where the second line uses \eqref{eq:fullsum}.

Both \(d\mapsto g_d^2\) and \(\mu\) are multiplicative. For each
\(q^e\parallel m\), only the local divisors \(q^e\) and \(q^{e-1}\)
contribute, with M\"obius coefficients \(1\) and \(-1\). Hence
\begin{equation}\label{eq:cancel}
 \sum_{d\mid m}\mu(m/d)g_d^2
 =\prod_{q^e\parallel m}\bigl(g_{q^e}^2-g_{q^{e-1}}^2\bigr).
\end{equation}
Since \(x\ne0\), there is a prime power \(q^e\parallel m\) with
\(g_{q^e}<q^e\). Thus \(g_{q^e}\mid q^{e-1}\) and
\[
 g_{q^{e-1}}=\gcd(u,v,q^{e-1})=g_{q^e}.
\]
The product in \eqref{eq:cancel} therefore vanishes. The remaining
sum in
\eqref{eq:mobius-construction} is
\[
 \sum_{d\mid m}\mu(m/d)d^2
 =\prod_{q^e\parallel m}(q^{2e}-q^{2e-2})
 =2n_m.
\]
Substitution into \eqref{eq:mobius-construction} gives
\(d_p(\Phi_m(x),0)^p=c_p n_m\). In particular,
\[
 d_1(\Phi_m(x),0)=\frac{n_m}{4},\qquad
 d_2(\Phi_m(x),0)^2=\frac{n_m}{12}.
\]
\end{proof}

Since \(\Phi_m\) is a homomorphism, the difference of the images of two
distinct elements is the image of a nonzero element. The lemma proves
that its image is equilateral in both metrics.

For prime \(m\), one has \(n_m=(m^2-1)/2\). In this case \(\Phi_m\)
is the two-dimensional instance of the construction of Ge, Xu and
Zhou \cite[Section~5.1]{GXZ}.

Let \(p\in\{1,2\}\) and let \(G\le\T^n\) be a finite
\(d_p\)-equilateral subgroup of order \(M\ge2\) with common
distance \(\delta>0\). Its dual group is
\[
 H=\widehat G=\operatorname{Hom}(G,\T),
 \qquad |H|=M.
\]
For \(v\in H\) and \(x\in G\), write \(\langle v,x\rangle=v(x)\in\T\).
The corresponding complex character is
\(x\mapsto e^{2\pi\mathrm{i}\langle v,x\rangle}\).

For a prime \(q\), let \(H_q\) be the \(q\)-primary component and
let \(v_q\) denote the component of \(v\in H\) in \(H_q\). Write
\(\F_q\) for the field with \(q\) elements. Set
\[
 \begin{gathered}
  H_q=\{v\in H:q^jv=0\text{ for some integer }j\ge0\},\\
  qH_q=\{qw:w\in H_q\},\qquad
  r_q=\dim_{\F_q}(H_q/qH_q).
 \end{gathered}
\]
By the first isomorphism theorem, multiplication by \(q\) on \(H_q\)
has kernel of size \([H_q:qH_q]=q^{r_q}\).

For \(1\le j\le n\), let \(\chi_j\in H\) be the coordinate character
\(\chi_j(x)=x_j\). On \(H\setminus\{0\}\), define
\begin{equation}\label{eq:multiplicities}
 a(v)=|\{j:\chi_j=v\}|+|\{j:\chi_j=-v\}|,
 \qquad
 \sum_{v\ne0}a(v)\le 2n.
\end{equation}
In particular, a coordinate \(\chi_j\ne0\) with \(\chi_j=-\chi_j\)
is counted twice in \(a(\chi_j)\). Coordinates with \(\chi_j=0\)
contribute nothing to the sum.

For each positive integer \(k\) and a function
\(b\colon H\setminus\{0\}\to\mathbb C\), define \(S_k b\) by
\[
 (S_k b)(v)=\sum_{\substack{w\ne0\\kw=v}}b(w)
 \qquad (v\ne0).
\]

The next lemma is the torus form of Wood's multiplicity formulas
\cite[Theorems~9.1 and~10.2--10.4]{Wood}, with a normalization
adapted to the signed counts \(a(v)\).

\begin{lemma}\label{lem:multiplicities}
There exist a constant \(A>0\) and a function \(B\colon H_2\to[1,\infty)\)
such that for every \(v\ne0\),
\begin{equation}\label{eq:character-multiplicity}
 a(v)=A B(v_2)
   \prod_{\substack{q\mid M,\ q\ {\rm odd}\\v_q\in qH_q}}
                  (1-q^{r_q-2}).
\end{equation}
If \(p=1\) or \(H_2=\{0\}\), one may take \(B\equiv1\). For \(p=2\)
and \(H_2\ne\{0\}\), one may take
\begin{equation}\label{eq:two-factor}
 B(v_2)=1+\sum_{j\ge1}2^{-j-1}
            |\{w_2\in H_2:2^jw_2=v_2\}|.
\end{equation}
In particular, \(B(v_2)\ge1\), with equality whenever \(v_2\notin2H_2\).
\end{lemma}

\begin{proof}
\emph{The Fourier equations.}
Let \(f_p=\rho^p\) on \(\T\). For \(k\in\Z\), its Fourier coefficient is
\[
 \widehat f_p(k)=\int_{-1/2}^{1/2} f_p(t)e^{-2\pi\mathrm{i}kt}\,\mathrm{d}t .
\]
For each nonzero \(k\), put
\(\omega=2\pi k\). Since \(f_p(t)=|t|^p\) on the integration
interval and \(f_p\) is even,
\begin{align}
 \widehat f_1(k)
 &=2\left[\frac{t\sin(\omega t)}{\omega}
                  +\frac{\cos(\omega t)}{\omega^2}\right]_{0}^{1/2}
   =\frac{(-1)^k-1}{2\pi^2 k^2}, \label{eq:f1}\\[2pt]
 \widehat f_2(k)
 &=2\left[\frac{t^2\sin(\omega t)}{\omega}
          +\frac{2t\cos(\omega t)}{\omega^2}
          -\frac{2\sin(\omega t)}{\omega^3}\right]_{0}^{1/2}
   \notag\\
 &=\frac{(-1)^k}{2\pi^2 k^2}. \label{eq:f2}
\end{align}
These coefficients are absolutely summable. By uniqueness of the
Fourier coefficients of a continuous function, the Fourier series
converges uniformly to \(f_p\).

For \(x\in G\), equidistance gives
\[
 F_p(x):=d_p(x,0)^p=\delta^p(1-\one_{x=0}).
\]
Orthogonality of characters on \(G\) therefore yields
\[
 \widehat F_p(v)
 =\frac1M\sum_{x\in G}F_p(x)e^{-2\pi\mathrm{i}\langle v,x\rangle}
 =-\frac{\delta^p}{M}
 \qquad(v\ne0).
\]
In \(a\), each nonzero coordinate contributes once for \(\chi_j\)
and once for \(-\chi_j\). By evenness of \(f_p\),
\[
 F_p(x)=\frac12\sum_{w\ne0}a(w)f_p(\langle w,x\rangle).
\]
The frequency \(k\) of \(f_p(\langle w,x\rangle)\) contributes to
\(\widehat F_p(v)\) precisely when \(kw=v\). By the evenness of
the multiplicities and the Fourier coefficients, the contributions
from positive and negative frequencies agree. For \(v\ne0\),
\[
 \widehat F_p(v)=\sum_{k\ge1}\widehat f_p(k)(S_ka)(v).
\]
For \(p=1\), \eqref{eq:f1} gives zero for even \(k\) and
\(-1/(\pi^2k^2)\) for odd \(k\). For \(p=2\), we use
\eqref{eq:f2} directly.

Write \(\one\) for the constant function
with value \(1\) on \(H\setminus\{0\}\). Multiplying the two
equations by \(-\pi^2\) and \(-2\pi^2\), respectively, gives
\begin{align}
 \sum_{\substack{k\ge1\\k\text{ odd}}}\frac{S_k a}{k^2}
 &=\frac{\pi^2\delta}{M}\one \qquad(p=1), \label{eq:lee-equation}\\
 \sum_{k\ge1}\frac{(-1)^{k+1}}{k^2}S_k a
 &=\frac{2\pi^2\delta^2}{M}\one \qquad(p=2). \label{eq:squared-lee-equation}
\end{align}

\noindent\emph{Inversion of the operators.}
Equip functions on \(H\setminus\{0\}\) with the norm
\[
 \|b\|_1=\sum_{v\ne0}|b(v)|.
\]
Write \(\|S\|_{1\to1}\) for the induced norm of a linear operator \(S\).
For \(k,\ell\ge1\),
\[
 S_kS_\ell=S_{k\ell},\qquad \|S_k\|_{1\to1}\le1.
\]
Indeed, \(k\ell w\ne0\) forces \(\ell w\ne0\), and each
\(w\ne0\) contributes to at most one output of \(S_k\).
The operator series therefore converge absolutely. In the sums below,
odd indices are positive integers. Using the M\"obius function
\(\mu\), we obtain
\begin{equation}\label{eq:Uinverse}
 U=\sum_{k\ {\rm odd}}\frac{S_k}{k^2},
 \qquad U^{-1}=\sum_{k\ {\rm odd}}\frac{\mu(k)S_k}{k^2}.
\end{equation}
Indeed, multiplication and regrouping by the product \(r\) of the
two odd indices gives
\[
 \sum_{r\ {\rm odd}}\frac{S_r}{r^2}\sum_{k\mid r}\mu(k)=S_1=I,
\]
where \(I\) is the identity operator.

To invert \eqref{eq:squared-lee-equation}, write a positive integer
as \(2^j k\), with \(k\) odd. The coefficient is positive for \(j=0\)
and negative for \(j\ge1\). Using \(S_{2^jk}=S_2^jS_k\) and
\[
 \sum_{j\ge1}4^{-j}S_2^j=\tfrac14 S_2(I-\tfrac14 S_2)^{-1},
\]
we write the operator on the left as
\begin{align*}
 U\left(I-\sum_{j\ge1}4^{-j}S_2^j\right)
 &=U(I-\tfrac12 S_2)(I-\tfrac14 S_2)^{-1}.
\end{align*}
The two geometric series involved converge in operator norm. All
the operators commute, so the inverse is \(U^{-1}W\). Multiplying
the geometric series for \((I-\tfrac12 S_2)^{-1}\) by
\(I-\tfrac14 S_2\) gives
\begin{equation}\label{eq:Winverse}
 W=(I-\tfrac14 S_2)(I-\tfrac12 S_2)^{-1}
   =I+\sum_{j\ge1}2^{-j-1}S_2^j.
\end{equation}

\noindent\emph{Evaluation on the primary components.}
For \(k\) odd and squarefree, \((S_k\one)(v)\) counts solutions to
\(kw=v\) in \(H\), since \(v\ne0\) excludes \(w=0\).

For each odd prime \(q\), let \(\kappa_q(v)\) be the number of
solutions to \(qz_q=v_q\) in \(H_q\). Each nonempty fiber is a
coset of the kernel of multiplication by \(q\), which has size
\(q^{r_q}\). Hence
\[
 \kappa_q(v)=
 \begin{cases}
  q^{r_q}, & v_q\in qH_q,\\
  0, & v_q\notin qH_q .
 \end{cases}
\]
In particular, \(\kappa_q(v)=1\) when \(q\nmid M\), since \(H_q\)
is then trivial.

For \(q\mid k\), write \(k=qk'\) with \(\gcd(k',q)=1\). The
change of variables \(z_q=k'w_q\) is a bijection on \(H_q\) and gives
\[
 kw_q=v_q\quad\Longleftrightarrow\quad qz_q=v_q.
\]
There are therefore \(\kappa_q(v)\) solutions on this component.
For \(q\nmid k\), the solution on \(H_q\) is unique. Taking the
product over the components gives
\[
 (S_k\one)(v)=\prod_{q\mid k}\kappa_q(v).
\]
For odd squarefree \(k\), the coefficient factors as
\[
 \frac{\mu(k)}{k^2}=\prod_{q\mid k}(-q^{-2}).
\]
Substitution into
\eqref{eq:Uinverse} therefore gives the absolutely convergent product
\begin{equation}\label{eq:Euler-multiplicity}
 (U^{-1}\one)(v)=\prod_{q\ {\rm odd\ prime}}(1-q^{-2}\kappa_q(v)).
\end{equation}
The factors for \(q\) not dividing \(M\) give the positive constant
\[
 \prod_{\substack{q\nmid M\\q\text{ odd}}}(1-q^{-2}).
\]
The remaining factors give the product in
\eqref{eq:character-multiplicity}. For \(p=1\), \(A\) is this
constant times \(\pi^2\delta/M\).

For \(p=2\), apply \(W\) in \eqref{eq:Winverse} to
\(U^{-1}\one\). On each odd primary component, multiplication
by \(2^j\) is invertible and preserves \(qH_q\).

Thus all solutions
of \(2^jw=v\) give the same value in \eqref{eq:Euler-multiplicity},
and only the component in \(H_2\) contributes to their number. Hence
\[
 \bigl[S_2^j(U^{-1}\one)\bigr](v)
 = (U^{-1}\one)(v)\,\bigl|\{w_2\in H_2:2^jw_2=v_2\}\bigr|.
\]
Substituting into \eqref{eq:Winverse} gives the factor
\eqref{eq:two-factor}. In this case \(A\) is the Euler product
over odd primes not dividing \(M\), times \(2\pi^2\delta^2/M\).

If \(H_2=\{0\}\), the factor in \eqref{eq:two-factor} reduces to
\[
 1+\sum_{j\ge1}2^{-j-1}=\frac32,
\]
which we absorb into \(A\).
\end{proof}

For an odd prime \(q\), the condition \(v\in qH\) in Wood's
formula is equivalent to \(v_q\in qH_q\). For the squared Lee
weight on a group of even order, write
\(2^\beta\) for the exponent of \(H_2\) and let \(K_j\) be the
kernel of multiplication by \(2^j\) on \(H_2\). The factor
in \eqref{eq:two-factor} satisfies
\[
 2B(v_2)
 =2+\sum_{\substack{1\le j<\beta\\v_2\in 2^jH_2}}
      2^{-j}|K_j|+\one_{v_2=0}\,2^{1-\beta}|H_2|.
\]
The constant \(2\) and the finite sum reproduce Wood's factor for
moduli of \(2\)-power order \cite[Theorem~10.3]{Wood}. The last term
reproduces the additional summand for a mixed even modulus
\cite[Theorem~10.4]{Wood}.

For integers \(d\ge1\) and \(r\ge0\), let \(C_d^r\) denote the
direct product of \(r\) copies of the cyclic group \(C_d=\Z/d\Z\).
We use \(C_d^0=\{0\}\). For positive integers \(a,b,d\),
recall the circle moment and define its increment by
\[
 \mathcal M_p(d)=\frac1d\sum_{j=0}^{d-1}\rho(j/d)^p,
 \qquad
 \Delta_p(a,b)=\mathcal M_p(ab)-\mathcal M_p(a).
\]
Suppose \(G\le\T^n\) is a finite \(d_p\)-equilateral subgroup of
order at least two and common distance \(\delta>0\).
For \(K\le G\), the order of its \(j\)-th coordinate image is
\[
 m_j(K)=|\chi_j(K)|,\qquad \chi_j(x)=x_j.
\]
The restriction of \(\chi_j\) to \(K\) has fibers of equal size.

The point \(0\) contributes zero to the average, and each other
point contributes \(\delta^p\). Therefore
\begin{equation}\label{eq:subgroup-average}
 \sum_{j=1}^n \mathcal M_p\bigl(m_j(K)\bigr)
    =\frac1{|K|}\sum_{x\in K}d_p(x,0)^p
    =\delta^p(1-|K|^{-1}).
\end{equation}

\begin{lemma}\label{lem:higher-necessary}
Let \(1\le p<\infty\) and let \(G\le\T^n\) be a finite
\(d_p\)-equilateral subgroup.
\begin{enumerate}
\item If \(G\) contains \(C_a^r\times C_b^s\), where \(a,b\) are
distinct primes and \(r,s\) are positive integers, then
\[
 \Delta_p(a,b)\le a^{-r}\mathcal M_p(b).
\]
\item If \(G\) contains \(C_{q^2}\times C_q^{r-1}\), where \(q\) is
prime and \(r\) is a positive integer, then
\[
 \Delta_p(q,q)\le q^{-r}\mathcal M_p(q).
\]
\end{enumerate}
\end{lemma}

\begin{proof}
Put \(D=\delta^p\).
In the first case restrict to the subgroup \(A\times B\), where
\(A=C_a^r\) and \(B=C_b^s\).

Let \(u\) count the coordinates nontrivial on both factors and
let \(v\) count those trivial on \(A\) and nontrivial on \(B\).
Since \(a\) and \(b\) are distinct primes, the image orders are
\[
 \bigl(m_j(A),m_j(B),m_j(A\times B)\bigr)=
 \begin{cases}
  (a,b,ab), & \text{counted by }u,\\
  (1,b,b), & \text{counted by }v.
 \end{cases}
\]
Every other coordinate has the same image on \(A\) as on \(A\times B\).

By \eqref{eq:subgroup-average} on \(B\),
\[
 (u+v)\mathcal M_p(b)=D(1-b^{-s}).
\]
Subtracting the average on \(A\) from that on \(A\times B\) gives
\begin{align*}
 u\Delta_p(a,b)+v\mathcal M_p(b)
   &=D a^{-r}(1-b^{-s})\\
   &=a^{-r}(u+v)\mathcal M_p(b).
\end{align*}
Since \(u+v>0\) and \(a^{-r}<1\), this identity forces \(u>0\).
Rearranging gives
\[
 u\Delta_p(a,b)
 =a^{-r}u\mathcal M_p(b)+(a^{-r}-1)v\mathcal M_p(b)
 \le a^{-r}u\mathcal M_p(b).
\]
Division by \(u\) gives the first inequality.

In the second case let \(K=C_{q^2}\times C_q^{r-1}\) be the given
subgroup. Use the two subgroups
\[
 A=\{x\in K:qx=0\},
 \qquad B=qK=\{qx:x\in K\}.
\]
These groups have orders
\[
 |K|=q^{r+1},\qquad |A|=q^r,\qquad |B|=q.
\]
Let \(u\) count the coordinates with image order \(q^2\) on \(K\).
These are precisely the coordinates nontrivial on \(B\).
Since \(B\le A\) and \(qA=\{0\}\), their image order on \(A\) is \(q\).

The contribution of coordinate \(j\) to the difference of averages is
\[
 \mathcal M_p\bigl(m_j(K)\bigr)-\mathcal M_p\bigl(m_j(A)\bigr).
\]
If \(m_j(K)\le q\), both orders are in \(\{1,q\}\) and
\(m_j(A)\mid m_j(K)\). The only pair of these orders with a
nonzero contribution is \((m_j(K),m_j(A))=(q,1)\).
Let \(v\) count these coordinates.

Using \eqref{eq:subgroup-average} first on \(B\) and then taking the
difference for \(K\) and \(A\), we get
\begin{align*}
 u\mathcal M_p(q)&=D(1-q^{-1}),\\
 u\Delta_p(q,q)+v\mathcal M_p(q)&=Dq^{-r}(1-q^{-1})
                         =q^{-r}u\mathcal M_p(q).
\end{align*}
Thus \(u>0\) and
\[
 u\Delta_p(q,q)
 =q^{-r}u\mathcal M_p(q)-v\mathcal M_p(q)
 \le q^{-r}u\mathcal M_p(q).
\]
Division by \(u\) gives the second inequality.
\end{proof}

\begin{lemma}\label{lem:higher-moments}
If \(a\ge b\ge3\) are odd integers and \(p\ge3\), then
\[
 \Delta_p(a,b)>a^{-2}\mathcal M_p(b).
\]
\end{lemma}

\begin{proof}
Let \(X,Y\) be independent and uniformly distributed on the
representatives in \((-1/2,1/2]\) of the subgroups of \(\T\) of
orders \(a\) and \(b\), respectively. Since \(a\) is odd, \(X\)
is symmetric.

The possible values of \(ab(X+Y/a)\) are \(bj+k\), where
\[
 -\frac{a-1}{2}\le j\le\frac{a-1}{2},
 \qquad
 -\frac b2<k\le\frac b2,\qquad j,k\in\Z.
\]
These form consecutive disjoint blocks of size \(b\), all in
\((-ab/2,ab/2]\). Thus \(X+Y/a\) is uniform on the representatives
of the subgroup of order \(ab\). Writing \(\mathbb E\) for expectation,
we obtain
\[
 \Delta_p(a,b)=\mathbb E\bigl[|X+Y/a|^p\bigr]-\mathbb E\bigl[|X|^p\bigr].
\]

For \(p\ge3\), the function \(f(x)=|x|^p\) on \(\mathbb R\) has
convex second derivative. Applying the integral form of Taylor's
formula to \(f(x+y)\) and \(f(x-y)\) gives
\begin{align*}
 \frac{f(x+y)+f(x-y)}{2}-f(x)
 &=\int_0^{|y|} (|y|-t)
         \frac{f''(x+t)+f''(x-t)}2\,\mathrm{d}t\\
 &\ge \frac{p(p-1)}2 |x|^{p-2}y^2.
\end{align*}
For each fixed \(y\), symmetry of \(X\) gives
\[
 \mathbb E[f(X+y)]=\mathbb E[f(X-y)].
\]
Apply the preceding inequality with \(x=X\) and \(y=Y/a\), and
use independence to obtain
\begin{equation}\label{eq:higher-taylor}
 \Delta_p(a,b)\ge
 \frac{p(p-1)}{2a^2}\mathcal M_{p-2}(a)\mathcal M_2(b).
\end{equation}
Put \(h=(a-1)/2\) and \(R_a=h/a\). Comparing the right-endpoint sum
of \(t^{p-2}\) on \([0,1]\) to its integral gives
\begin{align*}
 \mathcal M_{p-2}(a)
 &= \frac{2h}{a}R_a^{p-2}
       \frac1h\sum_{j=1}^h(j/h)^{p-2}\\
 &> \left(1-\frac1a\right)\frac{R_a^{p-2}}{p-1}.
\end{align*}
Since \(\frac p2(1-\frac1a)\ge1\) and \(b\) is odd with \(b\le a\),
we have
\[
 \frac{p(p-1)}2\mathcal M_{p-2}(a)>R_a^{p-2},
 \qquad
 |Y|\le\frac{b-1}{2b}\le R_a.
\]
Since \(|Y|^p\le R_a^{p-2}|Y|^2\), taking expectations gives
\(\mathcal M_p(b)\le R_a^{p-2}\mathcal M_2(b)\). Together with
\eqref{eq:higher-taylor}, this gives
\[
 a^2\Delta_p(a,b)>R_a^{p-2}\mathcal M_2(b)\ge\mathcal M_p(b).
\]
\end{proof}

\section{Proofs of the main results}

\begin{proof}[Proof of Theorem~\ref{thm:main}]
Fix \(p\in\{1,2\}\).

\noindent\emph{Lower bound.}
Lemma~\ref{lem:construction} gives an equilateral subgroup of
order \(m^2\) in dimension \(n_m\) for each odd \(m\ge3\).
We first choose \(m\) so that this subgroup fits in dimension \(n\).
Fix a product \(P\) of distinct odd primes and put
\[
 D_P=\prod_{q\mid P}(1-q^{-2}).
\]
For all sufficiently large \(n\), let \(m=m(n,P)\) be the
largest odd multiple of \(P\) with
\(m\le\sqrt{2n/D_P}\). Consecutive odd multiples of \(P\) differ
by \(2P\), so
\[
 0\le\sqrt{2n/D_P}-m<2P.
\]
Since \(P\mid m\), the construction has dimension
\[
 n_m=\frac{m^2}{2}\prod_{q\mid m}(1-q^{-2})
 \le \frac{m^2D_P}{2}\le n .
\]
Appending \(n-n_m\) zero coordinates preserves all distances.
It follows that
\[
 s_p(n)\ge s_p(n_m)\ge m^2.
\]
Next take \(n\to\infty\) with \(P\) fixed. The bound on the choice
of \(m\) gives
\[
 0\le \sqrt{\frac{2}{D_P}}-\frac{m}{\sqrt n}<\frac{2P}{\sqrt n}.
\]
Therefore
\[
 \liminf_{n\to\infty}\frac{s_p(n)}n
 \ge \lim_{n\to\infty}\frac{m^2}{n}
 =\frac{2}{D_P}.
\]
Finally, let \(P_t\) be the product of the first \(t\) odd primes
and take \(t\to\infty\) in the resulting lower bound. The Euler
product for the Riemann zeta function gives
\[
 \lim_{t\to\infty}D_{P_t}
 =\prod_{q\ {\rm odd\ prime}}(1-q^{-2})
 =\frac{\zeta(2)^{-1}}{1-2^{-2}}
 =\frac8{\pi^2}.
\]
The lower bound holds for each fixed \(P_t\), so
\[
 \liminf_{n\to\infty}\frac{s_p(n)}n
 \ge\lim_{t\to\infty}\frac{2}{D_{P_t}}
 =\frac{\pi^2}{4}.
\]

\noindent\emph{Upper bound.}
Let \(G\le\T^n\) be a finite \(d_p\)-equilateral subgroup of order
\(M\ge2\), and use the notation of Lemma~\ref{lem:multiplicities}.

First consider the cases in which the product in
\eqref{eq:character-multiplicity} is empty for every \(v\ne0\).
This holds if \(H\) is a \(2\)-group. It also holds if \(H\) is an
elementary abelian \(q\)-group for an odd prime \(q\), since
\(H=H_q\) and \(qH_q=\{0\}\).

In either case every nonzero character has positive multiplicity, so
\[
 M-1\le\sum_{v\ne0}a(v)\le2n.
\]

For the remaining groups, we first bound the ranks of the odd
primary components. Let \(\mathcal P\) be the set of odd prime
divisors of \(M\). For each \(q\in\mathcal P\), choose \(v\ne0\) so
that \(1-q^{r_q-2}\) is the only factor in the product in
\eqref{eq:character-multiplicity}. This requires
\[
 v_q\in qH_q,\qquad
 v_\ell\notin\ell H_\ell\quad(\ell\in\mathcal P\setminus\{q\}).
\]
If \(H\) has another nontrivial primary component, take \(v_q=0\)
in \(qH_q\) and choose the other entries as above, with \(v_2\ne0\)
if the only other nontrivial component is \(H_2\).

If \(H=H_q\), then \(H_q\) is not elementary abelian, so there is
a nonzero choice of \(v_q\) in \(qH_q\).

Since \(a(v)\ge0\) and \(AB(v_2)>0\), formula
\eqref{eq:character-multiplicity} gives
\[
 0\le\frac{a(v)}{AB(v_2)}=1-q^{r_q-2}
 \quad\Longrightarrow\quad
 q^{r_q-2}\le1
 \quad\Longrightarrow\quad
 r_q\le2.
\]

We next determine which characters have positive multiplicity.
Let \(\mathcal Q=\{q\in\mathcal P:r_q=2\}\). A factor in
\eqref{eq:character-multiplicity} with \(r_q=1\) is positive.
A factor with \(r_q=2\) vanishes precisely when \(v_q\in qH_q\).
Consequently, for a nonzero character \(v\),
\[
 a(v)>0
 \quad\Longleftrightarrow\quad
 v_q\notin qH_q\text{ for every }q\in\mathcal Q.
\]
If \(\mathcal Q\) is empty, this gives \(M-1\le2n\).

If \(\mathcal Q\) is nonempty, the condition on the right excludes
the zero character. For each \(q\in\mathcal Q\), the proportion
of allowed entries in \(H_q\) is
\[
 1-\frac{|qH_q|}{|H_q|}=1-q^{-2}.
\]
Multiplying these proportions counts the allowed characters among
the \(M\) characters of \(H\). Each contributes at least \(1\) to
the sum in \eqref{eq:multiplicities}, so
\begin{align*}
 M\prod_{q\in\mathcal Q}(1-q^{-2})
 &=\bigl|\{v\in H\setminus\{0\}:a(v)>0\}\bigr|\\
 &\le\sum_{v\ne0}a(v)
 \le 2n.
\end{align*}
The Euler product evaluated in the lower bound splits as
\begin{align*}
 \frac{8}{\pi^2}
 &=\prod_{q\ {\rm odd\ prime}}(1-q^{-2})\\
 &=\prod_{q\in\mathcal Q}(1-q^{-2})
   \prod_{\substack{q\ {\rm odd\ prime}\\q\notin\mathcal Q}}(1-q^{-2})\\
 &\le\prod_{q\in\mathcal Q}(1-q^{-2}),
\end{align*}
since the product over the omitted primes is at most \(1\).
Combining the inequalities gives
\[
 \frac{8M}{\pi^2}\le 2n
 \quad\Longrightarrow\quad
 M\le\frac{\pi^2}{4}n.
\]
In the other cases \(M\le2n+1\), which also covers the trivial
subgroup. Taking the maximum over all equilateral subgroups gives
\eqref{eq:upper-main}. Dividing that bound by \(n\) yields
\[
 \limsup_{n\to\infty}\frac{s_p(n)}{n}
 \le \lim_{n\to\infty}
       \max\left\{2+\frac1n,\frac{\pi^2}{4}\right\}
 =\frac{\pi^2}{4}.
\]
Finally, combining the upper and lower limits gives
\[
 \frac{\pi^2}{4}
 \le\liminf_{n\to\infty}\frac{s_p(n)}{n}
 \le\limsup_{n\to\infty}\frac{s_p(n)}{n}
 \le\frac{\pi^2}{4},
\]
which proves \eqref{eq:limit-main}.
\end{proof}

\begin{proof}[Proof of Theorem~\ref{thm:higher}]
Fix \(p\ge3\) and an odd composite \(m\). An equilateral subgroup
embedding of \(C_m^2\) would restrict to one on each of its
subgroups. We will find a subgroup for which the necessary moment
inequality from Lemma~\ref{lem:higher-necessary} fails.

First suppose \(q^2\mid m\) for some prime \(q\). For each
divisor \(d\mid m\), the class of \(m/d\) has order \(d\) in
\(C_m\). Taking \(d=q^2\) in the first coordinate and \(d=q\)
in the second gives the subgroup
\[
 \bigl\langle(m/q^2,0),(0,m/q)\bigr\rangle
 \cong C_{q^2}\times C_q .
\]
An equilateral embedding of this subgroup would give, by
Lemma~\ref{lem:higher-necessary}(2) with \(r=2\),
\[
 \Delta_p(q,q)\le q^{-2}\mathcal M_p(q).
 \]
Since \(q\ge3\) is odd, we may take \(a=b=q\) in
Lemma~\ref{lem:higher-moments} to obtain
\[
 \Delta_p(q,q)>q^{-2}\mathcal M_p(q).
\]
Thus the required inequality fails for this subgroup.

It remains to consider squarefree \(m\). Since \(m\) is composite,
choose distinct odd prime divisors \(a>b\). The class of \(m/(ab)\)
generates a cyclic subgroup of order \(ab\) in each coordinate, so
\(C_m^2\) contains a copy of \(C_{ab}^2\). By the Chinese remainder
theorem,
\[
 C_{ab}^2\cong(C_a\times C_b)^2\cong C_a^2\times C_b^2.
\]
For this subgroup, the necessary condition in
Lemma~\ref{lem:higher-necessary}(1) with \(r=s=2\) is
\[
 \Delta_p(a,b)\le a^{-2}\mathcal M_p(b).
\]
Since \(a>b\ge3\) are odd, Lemma~\ref{lem:higher-moments} applies
to this pair and gives
\[
 \Delta_p(a,b)>a^{-2}\mathcal M_p(b).
\]
The required inequality fails in this case as well. Hence
\(C_m^2\) has no \(d_p\)-equilateral subgroup embedding.
\end{proof}

\begin{proof}[Proof of Corollary~\ref{cor:alon}]
The upper-bound proof shows that if an equilateral subgroup has order
\(M>2n+1\), then some odd primary component of its dual has rank two.
In particular, \(q^2\mid M\) for some odd prime \(q\).

Taking \(m=9\) in \eqref{eq:count-primitive} gives
\[
 n_9=\frac{81}{2}\left(1-\frac19\right)=36,\qquad
 |\Phi_9((\Z/9\Z)^2)|=81 .
\]
The upper bound \eqref{eq:upper-main} gives
\[
 81\le s_p(36)\le\lfloor9\pi^2\rfloor=88.
\]
None of the integers from \(82\) to \(88\) is divisible by \(9\),
\(25\), or \(49\), the only odd prime squares at most \(88\).
Thus \(s_p(36)=81\).

For \(n=8\), put \(z=\Phi_3(x)\in\T^4\) for \(x\in(\Z/3\Z)^2\).
The map
\[
 (x,t)\longmapsto (z_i,z_i+t/2)_{i=1}^4,
 \qquad t\in\Z/2\Z,
\]
is a homomorphism. The first entry of each pair determines \(z\),
and the difference in any pair determines \(t\), so the map is
injective.

For \(t=0\) and \(x\ne0\), Lemma~\ref{lem:construction}
gives the distance \(2d_1(\Phi_3(x),0)=2\). For \(t=1\), the
identity \(\rho(u)+\rho(u+1/2)=1/2\) on \(\T\) gives
\[
 \sum_{i=1}^4\bigl(\rho(z_i)+\rho(z_i+1/2)\bigr)
 =4\cdot\tfrac12=2 .
\]
Thus the image is equilateral and has order \(18\) and exponent \(6\).
Its coordinate characters are precisely one from each opposite pair
whose \(3\)-primary component is nonzero, as prescribed by
\cite[Theorem~9.1]{Wood}.
By \eqref{eq:upper-main}, \(s_1(8)\le\lfloor2\pi^2\rfloor=19\).
Since \(19\) has no odd prime square divisor, \(s_1(8)=18\).

For the eventual inequality, \eqref{eq:limit-main} and \(e_p(n)\ge
s_p(n)\) give
\[
 \liminf_{n\to\infty}\frac{e_p(n)}{n}\ge\frac{\pi^2}{4}>2 .
\]
\end{proof}

\noindent\emph{Minimality.}
For odd \(m\ge3\), the least dimension of a torus containing a
\(d_p\)-equilateral subgroup isomorphic to \((\Z/m\Z)^2\) is
\[
 n_m=\frac{m^2}{2}\prod_{q\mid m}(1-q^{-2})
 \qquad(p=1,2).
\]
Identify the dual with \((\Z/m\Z)^2\) via the dot-product pairing
used in \(\Phi_m\). For each \(q^e\parallel m\), we have
\[
 H_q\cong(\Z/q^e\Z)^2,
 \qquad r_q=2.
\]
Formula \eqref{eq:character-multiplicity} gives equal positive
multiplicities on the primitive characters and zero on the other
nonzero characters. Each opposite pair must therefore occur at
least once, so at least \(n_m\) coordinates are required.
The construction \(\Phi_m\) attains this length.

After zero coordinates are removed, every such code is a
repetition of the primitive-character code up to coordinate
permutation and signs. This is the rank-two instance of Wood's
replication theorem \cite[Theorem~5.4]{Wood}, with the required
extension property supplied by Dyshko \cite[Theorems~1 and~2]{Dyshko}.

\begin{remark}[The example over \(\Z/9\Z\)]
Put \(R=\Z/9\Z\). The generator matrix of the code associated with
\(\Phi_9\) can be taken to have columns
\begin{equation}\label{eq:explicit-v9}
 V_9=(\{1,2,4\}\times R)
     \,\cup\,(\{3\}\times R^\times)
     \,\cup\,(\{0\}\times\{1,2,4\}).
\end{equation}
Here \(R^\times=\{1,2,4,5,7,8\}\) is the group of units of \(R\).
The columns \((1,0)\) and \((0,1)\) show that its two rows freely
generate the code over \(R\). For \(p=1,2\), write \(W_p(z)\) for
the sum of the \(p\)-th powers of the coordinate Lee weights
\(9\rho(z_j/9)\). For each nonzero codeword \(z\),
Lemma~\ref{lem:construction} gives
\[
 W_1(z)=\frac{9\cdot36}{4}=81,
 \qquad
 W_2(z)=\frac{9^2\cdot36}{12}=243.
\]

In the notation of the proof of Theorem~46 in arXiv version~1
\cite{BWpreprint}, the counts of projections with image \(3R\)
in the first-row subcode and in the full code are
\[
 n_1^{(1)}=6>0=n_1.
\]
The first count comes from the six columns with first entry \(3\).
The second vanishes because every column has a unit entry.
This contradicts the inequality \(n_1^{(1)}\le n_1\) used in
that proof.
\end{remark}

\section*{Declaration of generative AI and AI-assisted technologies
in the manuscript preparation process}

During the preparation of this work, the author used ChatGPT and
Codex (OpenAI) for language editing and to help check the manuscript,
including the Fourier coefficient and moment calculations. The author
reviewed the manuscript and takes full responsibility for its contents.


\begin{thebibliography}{99}

\bibitem{Alon}
N.~Alon, \emph{Equilateral sets in the torus}, preprint, 2026.
\href{https://web.math.princeton.edu/~nalon/PDFS/equitor.pdf}
     {Author's manuscript}.

\bibitem{AlonPudlak}
N.~Alon and P.~Pudl\'ak, \emph{Equilateral sets in \(\ell_p^n\)},
Geom. Funct. Anal. \textbf{13} (2003), 467--482.
\paperdoi{10.1007/s00039-003-0418-7}.

\bibitem{BNR}
D.~Bilyk, N.~Nagel and I.~Ruohoniemi, \emph{Minimizing point configurations
for tensor product energies on the torus},
\href{https://arxiv.org/abs/2510.25442v1}{arXiv:2510.25442v1}, 2025.
\paperdoi{10.48550/arXiv.2510.25442}.

\bibitem{BW}
E.~Byrne and V.~Weger, \emph{Bounds in the Lee metric and optimal codes},
Finite Fields Appl. \textbf{87} (2023), Paper No.~102151.
\paperdoi{10.1016/j.ffa.2022.102151}.

\bibitem{BWpreprint}
E.~Byrne and V.~Weger, \emph{Bounds in the Lee metric and optimal codes},
preprint version, \href{https://arxiv.org/abs/2112.06635v1}
{arXiv:2112.06635v1}, 2021.
\paperdoi{10.48550/arXiv.2112.06635}.

\bibitem{ChiangWolf}
J.~C.-Y.~Chiang and J.~K.~Wolf, \emph{On channels and codes for the
Lee metric}, Information and Control \textbf{19} (1971), 159--173.
\paperdoi{10.1016/S0019-9958(71)90791-1}.

\bibitem{Dyshko}
S.~Dyshko, \emph{The extension theorem for Lee and Euclidean weight
codes over integer residue rings}, Des. Codes Cryptogr. \textbf{87}
(2019), 1253--1269.
\paperdoi{10.1007/s10623-018-0521-2}.

\bibitem{OWR}
J.~Fox, P.~Keevash and W.~Samotij (organizers), \emph{Combinatorics},
Oberwolfach Rep. \textbf{23} (2026), 5--79.
\paperdoi{10.4171/OWR/2026/1}.

\bibitem{GXZ}
H.-J.~Ge, Z.~Xu and Y.~Zhou, \emph{Kusner's conjecture: Exact values
and linear bounds}, \href{https://arxiv.org/abs/2606.03987}
{arXiv:2606.03987}, 2026.
\paperdoi{10.48550/arXiv.2606.03987}.

\bibitem{GBK}
S.~Gupta, A.~Bamta and A.~Kumar, \emph{Characterization of some
specific Lee distance codes over finite rings}, Discrete Math.
Algorithms Appl. \textbf{17} (2025), no.~2, Paper No.~2450024.
\paperdoi{10.1142/S1793830924500241}.

\bibitem{Lee}
C.~Y.~Lee, \emph{Some properties of nonbinary error-correcting codes},
IRE Trans. Inform. Theory \textbf{4} (1958), 77--82.
\paperdoi{10.1109/TIT.1958.1057446}.

\bibitem{Luojun}
Luojun, \emph{Equidistant sets for additive kernels with finitely many
negative squares}, preprint, 2026.
\paperdoi{10.5281/zenodo.22272460}.

\bibitem{Petty}
C.~M.~Petty, \emph{Equilateral sets in Minkowski spaces},
Proc. Amer. Math. Soc. \textbf{29} (1971), 369--374.
\paperdoi{10.1090/S0002-9939-1971-0275294-8}.

\bibitem{Satyanarayana}
C.~Satyanarayana, \emph{Lee metric codes over integer residue rings},
IEEE Trans. Inform. Theory \textbf{25} (1979), 250--254.
\paperdoi{10.1109/TIT.1979.1056017}.

\bibitem{Swanepoel}
K.~J.~Swanepoel, \emph{Equilateral sets in finite-dimensional normed
spaces}, in \emph{Seminar of Mathematical Analysis}, Universidad de
Sevilla, Seville, 2004, 195--237.
\href{https://arxiv.org/abs/math/0406264}{arXiv:math/0406264}.
\paperdoi{10.48550/arXiv.math/0406264}.

\bibitem{Wood}
J.~A.~Wood, \emph{The structure of linear codes of constant weight},
Trans. Amer. Math. Soc. \textbf{354} (2002), 1007--1026.
\paperdoi{10.1090/S0002-9947-01-02905-1}.

\end{thebibliography}
\end{document}